\documentclass[11pt,a4paper]{article}
\usepackage[T1]{fontenc}
\usepackage{lmodern}
\usepackage{amsmath,amssymb,amsthm,mathtools}
\usepackage[margin=1in]{geometry}
\usepackage{microtype}
\usepackage{enumitem}
\usepackage[hidelinks]{hyperref}
\hypersetup{
  pdftitle={Improved upper bounds on off-diagonal Ramsey numbers},
  pdfauthor={Jie Ma and Fulin Yang},
  pdfsubject={Off-diagonal Ramsey numbers and independence in clique-free graphs},
  pdfkeywords={Ramsey numbers, Off-diagonal Ramsey, independence number, clique potentials}
}
\newtheorem{theorem}{Theorem}[section]
\newtheorem{conjecture}[theorem]{Conjecture}

\newtheorem{lemma}[theorem]{Lemma}
\newtheorem{claim}{Claim}
\newcommand{\E}{\mathbb E}
\allowdisplaybreaks[1]
\setlist[enumerate]{itemsep=4pt,topsep=5pt}
\title{Improved upper bounds on off-diagonal Ramsey numbers}
\author{Jie Ma\thanks{School of Mathematical Sciences, University of Science and Technology of China, Hefei 230026, China, and Yau Mathematical Sciences Center, Tsinghua University, Beijing 100084, China. Email: \href{mailto:jiema@ustc.edu.cn}{\texttt{jiema@ustc.edu.cn}}. Supported by the National Key Research and Development Program of China (grant 2023YFA1010201) and the National Natural Science Foundation of China (grant 12125106).}
  \qquad
  Fulin Yang\thanks{Qiuzhen College, Tsinghua University, Beijing 100084, China. Email: \href{mailto:yfl23@mails.tsinghua.edu.cn}{\texttt{yfl23@mails.tsinghua.edu.cn}}.}}
\date{}

\begin{document}
\maketitle

\begin{abstract}
We give two proofs that improve the upper bound of Li, Rousseau and Zang
(2001) on the off-diagonal Ramsey number $r(k,t)$ for every fixed $k\ge 4$. The stronger proof yields
\[
  r(k,t)\le \left(\frac{1}{(k-2)!}+o(1)\right)
            \frac{t^{k-1}}{(\log t)^{k-2}}
  \qquad\text{as }t\to\infty,
\]
reducing the leading constant by a factor of $(k-2)!$.
\end{abstract}

\section{Introduction}\label{sec:introduction}

The \emph{off-diagonal Ramsey number} $r(k,t)$ denotes the least integer $n$ such that every $K_k$-free graph on $n$ vertices contains an independent set of size $t$.
Throughout this paper, $k$ is fixed, $t\to\infty$, and all logarithms are natural.
The classical theorem of Erd\H{o}s and Szekeres~\cite{ES} gives
$r(k,t)\le\binom{t+k-2}{k-1}$.
Ajtai, Koml\'os and Szemer\'edi~\cite{AKS} improved this bound by a factor of order
$(\log t)^{k-2}$, proving that $r(k,t)=O_k\bigl(t^{k-1}/(\log t)^{k-2}\bigr)$
for every fixed $k\ge3$.
Shearer~\cite{Shearer} obtained an upper bound with leading constant $1$ for $k=3$.
Li, Rousseau and Zang~\cite{LRZ} extended this result to every fixed $k\ge 4$, proving that
\begin{equation}\label{eq:lrz}
  r(k,t)\le(1+o(1))\frac{t^{k-1}}{(\log t)^{k-2}} \qquad\text{as }t\to\infty.
\end{equation}
Their proof gives a lower bound on the independence number $\alpha(G)$ of a $K_k$-free
graph $G$ in terms of its average degree and the maximum number of triangles containing
a single edge.
Recently, OpenAI~\cite{OpenAIInd} proved a related lower bound on $\alpha(G)$ that depends only on
the order and average degree of $G$. Specifically, for every fixed $k\ge4$, there is a
constant $c_k>0$ such that every $n$-vertex $K_k$-free graph $G$ of average degree
$d\ge3$ satisfies
\begin{equation}\label{eq:independence}
  \alpha(G)\ge c_k\frac{n\log d}{d},
\end{equation}
confirming a longstanding conjecture of Ajtai, Erd\H{o}s, Koml\'os and Szemer\'edi~\cite{AEKS}.

Lower bounds for the off-diagonal Ramsey numbers $r(k,t)$ have also been extensively studied.
For $k=3$, following early work of Erd\H{o}s~\cite{Erdos61}, Kim~\cite{Kim}
established the correct order of magnitude $r(3,t)=\Theta(t^2/\log t)$.
Subsequent work~\cite{Bohman,BK,FGM,CJMS} led to the current best lower bound
$r(3,t)\ge(1/2+o(1))t^2/\log t$, due to Hefty, Horn, King and Pfender~\cite{HHKP}.
Thus, the best known upper and lower bounds for $r(3,t)$ differ by a factor of $2+o(1)$.
For $k=4$, Mattheus and Verstra\"ete~\cite{MV} were the first to obtain a lower bound
matching the power of $t$ in~\eqref{eq:lrz}. Using a sampling idea of Mubayi and
Verstra\"ete~\cite{MubayiV}, they proved that $r(4,t)=\Omega(t^3/(\log t)^4)$; also see \cite{HIVM}.
In a breakthrough, Brada\v{c}~\cite{Bradac} proved that $r(k,t)=\Omega_k(t^{k-1}/(\log t)^{2k-4})$ for every fixed $k\ge 5$, raising the exponent of $t$ from $(k+1)/2$ in Spencer's classical lower bound~\cite{Spencer} to $k-1$, which is optimal by~\eqref{eq:lrz}.
OpenAI subsequently proved that $r(k,t)=t^{k-1}/(\log t)^{k-2+o(1)}$ for $k=5$ in \cite{OpenAIFive} and
$k\ge6$ in a companion paper \cite{OpenAISharp}, settling the logarithmic exponent asymptotically. 
The same result for $k=4$ was deduced from \cite{OpenAIFive} independently by Chen~\cite{Chen} and Lin and Zhang~\cite{LinZhang}. After the first version of this paper was posted on arXiv, Shangguan~\cite{Shangguan} and Chen~\cite{Chen4} independently proved that $r(4,t)=\Omega(t^3/(\log t)^2)$. For more on the constructions, see the recent survey of Morris~\cite{Morris}.

\medskip

In this paper, we give two proofs that improve the upper bound
in~\eqref{eq:lrz} on the off-diagonal Ramsey number $r(k,t)$ for every
fixed $k\ge4$. The stronger proof yields the following bound.

\begin{theorem}\label{thm:main}
For every fixed integer $k\ge 3$,
\begin{equation}\label{eq:main}
  r(k,t)\le \left(\frac{1}{(k-2)!}+o(1)\right)
                 \frac{t^{k-1}}{(\log t)^{k-2}},
\end{equation}
where $o(1)\to0$ as $t\to\infty$.
\end{theorem}

For $k\ge 4$, this bound reduces the leading constant in~\eqref{eq:lrz} by a factor of $(k-2)!$.
Moreover, our proof gives the explicit error term $O_k(\log\log t/\log t)$
in place of the $o(1)$ in~\eqref{eq:main}.
This result was motivated by a question of Davies, Dhawan, Methuku, Nguyen and Seo~\cite{DDMNS}.
They asked whether, for each fixed $k\ge 4$, the constant $c_k$ in~\eqref{eq:independence}
can be replaced by $1-o(1)$ as $d\to\infty$, and observed that a positive answer
would imply~\eqref{eq:main}. We answer their question affirmatively in a special case
(see the proof of Theorem~\ref{thm:ramsey-independence}), which suffices to prove~\eqref{eq:main}
unconditionally. 
Our proof compares the leading coefficients for $r(k,t)$ and $r(k-1,t)$. To this end, for $k\ge 3$, write
\[
  b_k=\limsup_{t\to\infty}\frac{r(k,t)(\log t)^{k-2}}{t^{k-1}}.
\]
Note that the bounds of Shearer~\cite{Shearer} and Hefty, Horn, King and Pfender~\cite{HHKP} give
$1/2\le b_3\le1$.

We now present our two proofs in the form of the following two recursive upper bounds on $b_k$ in terms of $b_{k-1}$ for every $k\ge 4$.
We remark that in part~\textup{(ii)}, $c_k$ may be any positive constant for which~\eqref{eq:independence} holds for all sufficiently large $d$.

\begin{theorem}\label{thm:coefficients}
For every integer $k\ge4$, the following bounds hold.
\begin{enumerate}[label=\textnormal{(\roman*)},leftmargin=*]
\item $\displaystyle b_k\le\frac{b_{k-1}}{k-2}$, and hence $\displaystyle b_k\le\frac{b_3}{(k-2)!}$.
\item $\displaystyle b_k\le\frac{b_{k-1}}{1+(k-3)c_k}$, and hence
  $\displaystyle b_k\le b_3\prod_{j=4}^{k}\frac{1}{1+(j-3)c_j}$.
\end{enumerate}
\end{theorem}

Both proofs proceed by induction on the number of vertices and delete the
closed neighborhood of a uniformly random vertex. They differ in how they
estimate the effect of this deletion.
For part~\textup{(i)}, we optimize a potential function that assigns weights
to cliques according to their orders. Counting the cliques lost in the
deletion yields the divisor $k-2$ in the recurrence for $b_k$.
In fact, our argument also yields a new proof of Shearer's theorem~\cite{Shearer}.
The much shorter proof of part~\textup{(ii)} combines the deletion
argument of Li, Rousseau and Zang~\cite{LRZ} with the independence
bound~\eqref{eq:independence} of OpenAI~\cite{OpenAIInd}.
Both proofs give $b_k<1$ for every $k\ge4$. For a comparison of the
bounds they yield on $b_k$, we refer the reader to the discussion following
Theorem~\ref{thm:short}. In Section~\ref{sec:overview}, we illustrate
the main ideas of both proofs.

Note that Theorem~\ref{thm:coefficients} gives $b_k\to0$ as $k\to\infty$. We make the bold conjecture that $b_k$ already vanishes for some fixed $k$. By the recurrences of Theorem~\ref{thm:coefficients}, it would then vanish for all larger clique orders, giving the following equivalent formulation.

\begin{conjecture}\label{conj:vanishing}
For every sufficiently large fixed integer $k$,
\[
  r(k,t)=o\!\left(\frac{t^{k-1}}{(\log t)^{k-2}}\right)
  \qquad\text{as }t\to\infty.
\]
\end{conjecture}

\medskip

The remainder of the paper is organized as follows. In Section~\ref{sec:overview}, we sketch the proofs of both parts of Theorem~\ref{thm:coefficients}. In Section~\ref{sec:short}, we establish a deletion lemma for graphs in which each edge lies in few triangles and apply it to prove part~\textup{(ii)} of Theorem~\ref{thm:coefficients}. In Section~\ref{sec:factorial}, we use a potential function based on clique counts to prove Theorem~\ref{thm:main} and part~\textup{(i)} of Theorem~\ref{thm:coefficients}.
Our potential function approach appears to be quite flexible and may have further applications. 
As an illustration, we give
a short new proof of Shearer's theorem~\cite{Shearer} in
Appendix~\ref{app:shearer}.

\section{Overview of the proofs}\label{sec:overview}

We outline our two proofs of improved upper bounds on $r(k,t)$ for fixed $k\ge 4$ as $t\to\infty$. Let $G$ be
an $n$-vertex $K_k$-free graph with $\alpha(G)<t$.
In each proof, we choose a \emph{potential} $F(G)$ and show that $\alpha(G)\ge F(G)$, which, together with $\alpha(G)<t$, yields the desired upper bound on $n$.

A standard approach is to choose a vertex $v$ uniformly at random and
delete its closed neighborhood $N[v]$. Since we can add $v$ to any
independent set in $G-N[v]$, we have
\[
  \alpha(G)\ge \alpha(G-N[v])+1.
\]
Thus, to prove $\alpha(G)\ge F(G)$ by induction, it suffices to find a
vertex $v$ with $F(G)-F(G-N[v])\le 1$. Such a vertex exists whenever
the expectation $\E[F(G)-F(G-N[v])]\le 1$.

\paragraph{The short proof via the LRZ argument with a stronger starting bound.}
The proof of Theorem~\ref{thm:coefficients}\textup{(ii)} builds on the
deletion argument of Li, Rousseau and Zang~\cite{LRZ}. Our improvement
comes from a stronger starting value supplied by the independence
bound~\eqref{eq:independence} of OpenAI~\cite{OpenAIInd}.

Let $G$ be an $n$-vertex graph with average degree $d$, and suppose that each
edge lies in at most $m-1$ triangles. Li, Rousseau and Zang~\cite{LRZ} showed that
$\alpha(G)\ge(1-o(1))(n/d)\log(d/m)$ as $m,d/m\to\infty$.
Their proof uses the potential $F(G)=nf_m(d)$ for some decreasing
and convex function $f_m$. 
For a uniformly random vertex $v$, we have $\E[|N[v]|]=d+1$.
Using the triangle bound to control the change in average degree and
the convexity of $f_m$, we obtain
\[
  \E[F(G)-F(G-N[v])]
  \le (d+1)f_m(d)+d(d-m)f_m'(d).
\]
Setting the right-hand side equal to $1$ gives the differential equation
behind their bound. For $x\gg m$, its leading terms give
\[
  x(xf_m(x))'=xf_m(x)+x^2f_m'(x)\approx 1, \quad \mbox{ that is, } \quad (xf_m(x))'\approx 1/x.
\]

We now assume that $G$ is $K_k$-free for some fixed $k\ge 4$.
For $K_k$-free graphs, we seek a modification $g_m$ of $f_m$ with starting degree $d_0=m(\log m)^2$, where the independence
bound~\eqref{eq:independence} allows us to take $d_0g_m(d_0)\approx c\log m$ for some $c>0$. Integrating then gives the following
\[
  d\cdot g_m(d)-d_0\cdot g_m(d_0)=\int_{d_0}^d (xg_m(x))' dx\approx \int_{d_0}^d \frac{1}{x}dx=\log(d/d_0)=\log(d/m)-2\log\log m.
\]
Thus $d\cdot g_m(d)\approx \log(d/m)+c\log m$, an additive improvement of
$c\log m$ over the above bound of~\cite{LRZ}. Lemma~\ref{lem:deletion} makes this estimate precise.
Finally, applying the lemma with $d=r(k-1,t)$ and $m=t^{k-3}$ for $k\ge 4$ yields
the improved bound $b_k\le b_{k-1}/(1+(k-3)c_k)$.

\paragraph{The factorial bound via potentials involving higher-order cliques.}
The main ingredient in the proof of Theorem~\ref{thm:coefficients}\textup{(i)}
is Theorem~\ref{thm:ramsey-independence}.
To motivate its proof, recall the standard bound
\[
  \alpha(G)\ge pn-p^2e(G) \mbox{~~for every graph~} G \mbox{~and~} p\in [0,1].
\]
We may view the right-hand side as a potential that assigns weight $p$ to each vertex and subtracts $p^2$ for each edge, with $p$ optimized as a variable to give the maximum bound.
The study of potentials with vertex and edge terms has also appeared recently in~\cite{Davies,DDMNS,OpenAIInd}.

We extend this idea by introducing a sequence of potentials
$P_3,\ldots,P_k$ for fixed $k\ge 3$. The first includes a term for triangles, and each subsequent potential adds a term for cliques of the next order, with all weights depending on a single parameter $x$. Throughout, let $m_i(G)$ denote the number of $i$-cliques (i.e., cliques of order $i$) in a graph $G$.
With the parameters
$(\log t)^{-1}\gg p=q_3\gg\cdots\gg q_k>0$ chosen in
Subsection~\ref{subsec:4.1}, for each $3\le j\le k$ and
$x\in[0,q_j]$, we define
\[
  P_j(G,x)=M_j(x)|V(G)|-2x^2e(G)-\sum_{i=3}^j w_{j,i}(x)m_i(G).
\]
Thus, at the $j$th round, we assign weight $M_j(x)$ to each vertex and subtract $2x^2$ for each edge and $w_{j,i}(x)$ for each $i$-clique with $3\le i\le j$.
The proof of Theorem~\ref{thm:ramsey-independence} has two steps. 
\begin{itemize}
    \item First, we prove that every graph $G$ with at most $t^k$ vertices and $\alpha(G)\le t$ satisfies $P_j(G,x)\le(1+1/\log t)\alpha(G)$ uniformly over all $j$ and $x$ in the above ranges.
    \item Second, for a $K_k$-free graph $G$ with $\alpha(G)\le t$ and average degree at most $D$ as in Theorem~\ref{thm:ramsey-independence}, we choose $x\in [0,q_k]$ to optimize the leading term of $P_k(G,x)$.
\end{itemize}
These two steps guide our choice of the weights $M_j(x)$ and $w_{j,i}(x)$.

For the first step, we induct on $j$. Suppose the bound fails at round $j$. Consider a minimum counterexample $G$. We show that $P_j(G,\cdot)$ attains its maximum in $(0,q_j)$ (see Claim~\ref{cl:sampling-endpoint}). Since
$P_j(G,0)=0$, it suffices to verify the bound at the upper endpoint
$q_j$. For $j=3$, this follows from the Caro--Wei bound. For $j>3$,
let $H$ be the induced subgraph obtained by retaining each vertex of $G$
independently with probability $p^3$. By Lemma~\ref{lem:Pj-sample}
and the induction hypothesis,
\[
  P_j(G,q_j)\le \E[P_{j-1}(H,q_j/p^3)]
  \le (1+1/\log t)\E[\alpha(H)]
  \le (1+1/\log t)\alpha(G).
\]

Fix an interior maximizer $x\in(0,q_j)$ of $P_j(G,\cdot)$.
Our goal is to find a vertex $v$ for which deleting $N[v]$ costs at most $1+o(1)$. 
Write $z_v=P_j(G,x)-P_j(G-v,x)$ for the cost of deleting $v$
alone. 
In a smallest counterexample $G$, $z_v>0$, which gives $d(v)\le M_j(x)/(2x^2)$.
Using the vanishing derivative of $P_j(G,\cdot)$ at $x$, Claim~\ref{cl:mean-deletion-loss} further shows $\E[z_v]\leq M_j(x)-xM_j'(x)$.
We choose $M_j$ so that this upper bound is the reciprocal of the degree bound, that is,
\begin{equation}\label{eq:derivative}
  M_j(x)-xM_j'(x)=\frac{2x^2}{M_j(x)}
  \qquad\text{for all } x\in(0,q_j).
\end{equation}
Thus the expected sum of the deletion costs of the neighbors of $v$ satisfies
$\E\Bigl[\sum_{w\in N(v)}z_w\Bigr]
  =\E[d(v)z_v]
  \le \frac{M_j(x)}{2x^2}\bigl(M_j(x)-xM_j'(x)\bigr)=1.$
It remains to show that the difference between this expected sum and the cost of deleting $N[v]$ is $o(1)$, mainly by accounting for cliques meeting $N[v]$
in at least two vertices. For this we use the {\it larger} weight on $j$-cliques (note its exponent of $x$ is $j-1$ instead of $j$). In Claim~\ref{cl:common-neighbor-bound}, we use this weight to bound the
number of common neighbors of the endpoints of an edge. 
We then use this bound in Claim~\ref{cl:closed-neighborhood-deletion} to show that the aforementioned difference is $o(1)$. This proves our goal and therefore the first step. 

The arguments above also explain our choice of $M_j(x)$ in~\eqref{eq:v-weights}.
Solving \eqref{eq:derivative} gives the form $M_j(x)=2x\sqrt{C_j-\log x}$.
Then we choose $C_3$ so that $M_3(q_3)=2q_3$ for the Caro--Wei bound in Claim~\ref{cl:sampling-endpoint}, and the sampling identity~\eqref{equ:M_j} in Lemma~\ref{lem:Pj-sample} determines the remaining constants.

For the second step, we choose $x$ in terms of the average degree bound $D$ to maximize the leading term of $P_k(G,x)$.
Since $2e(G)\le nD$, the vertex and edge terms contribute at least
$n(M_k(x)-Dx^2)$. For $1\le Dx\le\log D$, we have
$M_k(x)=(2+o(1))x\sqrt{\log D}$. We therefore take
\[
  x=\sqrt{\log D}/D,
\]
which maximizes $2x\sqrt{\log D}-Dx^2$ and satisfies $x/q_k=o(1)$.
With this choice, the contribution of the vertex and edge terms to $P_k(G,x)$ is at least $(1-o(1))n\log D/D$.
Since $G$ is $K_k$-free, the $K_k$ term vanishes.
Counting cliques of orders $3$ through $k-1$ by successive extensions shows that their total deduction is $o(n/D)$.
Combining these estimates with the first step gives $\alpha(G)\ge P_k(G,x)/(1+1/\log t)\ge (1-o(1))n\log D/D$, completing the proof of Theorem~\ref{thm:ramsey-independence}.

Finally, since the degree bound $D$ supplied by the induction
satisfies $\log D\sim(k-2)\log t$, we obtain the recurrence
$b_k\le b_{k-1}/(k-2)$ in Theorem~\ref{thm:coefficients}\textup{(i)}.

\section{Proof of Theorem~\ref{thm:coefficients}\textup{(ii)}}\label{sec:short}

The goal of this section is to provide a short proof of the recurrence in Theorem~\ref{thm:coefficients}\textup{(ii)}, namely, $\displaystyle b_k\le b_{k-1}/(1+(k-3)c_k)$ for all $k\geq 4$. Here $c_k$ denotes any positive constant for which~\eqref{eq:independence} holds for all sufficiently large $d$. The existence of such a constant $c_k>0$ follows from the result of OpenAI~\cite{OpenAIInd}. Chen~\cite[Proposition~2.1]{Chen} used this fact to show that
$r(k,t)/r(k-1,t)=O_k(t/\log t)$.

Our aim in this section is to strengthen Chen's bound by giving an explicit leading coefficient in terms of $c_k$, as stated below.

\begin{theorem}\label{thm:short}
Fix $k\ge4$. For each $4\le j\le k$, let $c_j>0$ be a constant for which~\eqref{eq:independence}
holds for $K_j$-free graphs of sufficiently large average degree. Then, as $t\to\infty$,
\[
    \frac{r(k,t)}{r(k-1,t)}\le
    \left(\frac{1}{1+(k-3)c_k}+o(1)\right)
    \frac{t}{\log t}.
\]
In particular, we have
\begin{equation}\label{equ:shortPF}
    r(k,t)\le
    \left(\prod_{j=4}^{k}\frac{1}{1+(j-3)c_j}+o(1)\right)
    \frac{t^{k-1}}{(\log t)^{k-2}}.
\end{equation}
\end{theorem}

The short proof of Theorem~\ref{thm:short} shows that any positive choice of
$c_k$ in the independence bound~\eqref{eq:independence} suffices to improve
the leading coefficient in the bound of Li, Rousseau and Zang~\cite{LRZ},
giving $b_k<1$ for each fixed $k\ge4$. With the choices $c_k=\Theta(1/k)$
obtained by Kang~\cite{Kang} and Davies et al.~\cite{DDMNS}, the leading
coefficient in~\eqref{equ:shortPF} is $2^{-\Theta(k)}$ as $k\to\infty$.
Theorem~\ref{thm:main} improves this exponential decay to the factorial
factor $1/(k-2)!$, yielding sharper bounds on $r(k,t)$ and $b_k$.

To proceed, let us recall the following consequence of the result of Li, Rousseau and Zang~\cite{LRZ},
which states that if $G$ is an $n$-vertex $K_k$-free graph of average
degree at most $D$ and each edge lies in at most $m-1$ triangles, then
$\alpha(G)\ge (1-o(1))\frac{n}{D}\log(D/m)$ as $m\to\infty$ and $D/m\to\infty$.
Our main observation is that, for a hereditary class of graphs satisfying
the independence bound~\eqref{eq:independence} with constant $c>0$, we can
use this bound as the starting point for their deletion argument. As the
following lemma shows, this improves the logarithmic factor from
$\log(D/m)$ to $\log(D/m)+c\log m$.

\begin{lemma}\label{lem:deletion}
Let $\mathcal C$ be a class of graphs closed under taking induced subgraphs. Suppose that for
some fixed $c>0$, every $H\in\mathcal C$ of sufficiently large average degree $d$ satisfies $\alpha(H)\ge c\,|V(H)|(\log d)/d$. Let
$G\in\mathcal C$ have $n$ vertices and average degree at most $D$, and suppose that every edge of $G$ belongs to
at most $m-1$ triangles. If $m\to\infty$ and $D/m\to\infty$, then
\[
    \alpha(G)\ge (1-o(1))\frac nD
    \left(\log\frac Dm+c\log m\right).
\]
\end{lemma}

\begin{proof}
For the given $c>0$, choose $d_0\ge3$ so that the hypothesis
on $\mathcal C$ holds whenever $d\ge d_0$.
Take $m$ sufficiently large in terms of $c$ and $d_0$.
For $x\ge0$, set
\[
    f(x)=\frac{\log(1+x/m)+c\log m-3\log\log m}{x+m}.
\]
Before proceeding, we record a few properties of $f$. The numerator $(x+m)f(x)$ is increasing and exceeds $2$ for large $m$. Then  differentiation shows that
\[
    (x+m)f'(x)=\frac{1}{x+m}-f(x)<0
    \qquad \mbox{and} \qquad
    f''(x)=\frac{2(x+m)f(x)-3}{(x+m)^3}>0.
\]
Thus $f$ is positive, decreasing and convex. Using the first identity above, we also obtain
\begin{equation}\label{equ:short-1}
     (x+1)f(x)+x(x-m)f'(x)
    =\frac{x(x-m)}{(x+m)^2}+\frac{(2m+1)x+m}{x+m}f(x)
    \le1+(2m+1)f(x).   
\end{equation}
For $x\ge m(\log m)^2$, the monotonicity of $f(x)$ further gives that 
\begin{equation}\label{equ:short-2}
    (2m+1)f(x)
    \leq (2m+1)\cdot \frac{c\log m}{(m(\log m)^2+m)}
    \leq \frac{3c}{\log m}.
\end{equation}

We now prove by induction on $n$ that if $G\in \mathcal C$ has $n$ vertices and average degree $d$, and each edge of $G$ lies in at most $m-1$ triangles, then
\begin{equation}\label{eq:short-induction}
    \left(1+3c/\log m\right)\alpha(G)\ge n f(d).
\end{equation}

First, we show that \eqref{eq:short-induction} holds whenever $d\leq m (\log m)^2$. 
In this case, we have $\log(1+d/m)\leq 3\log \log m$ and thus $f(d)\leq \frac{c\log m}{d+m}$.
For $0\le d\le d_0$, \eqref{eq:short-induction} follows from the stronger bound
\[
  nf(d)\le n\frac{c\log m}{d+m}\leq n\frac{c\log m}{m}\le \frac{n}{d_0+1}
  \le \frac{n}{d+1}\le \alpha(G),
\]
where the third inequality holds for $m$ sufficiently large in terms of $c$
and $d_0$, and the last follows from the Caro--Wei bound~\cite{Caro,Wei}. For $d_0\le d\le m(\log m)^2$, it follows that
\[
    nf(d)\leq n\frac{c\log m}{d+m}\leq cn\frac{\log(d+m)}{d+m}\le cn\frac{\log d}{d}\leq \alpha(G),
\]
where the penultimate inequality uses the fact that $(\log x)/x$ decreases for $x\ge 3$, and the last inequality holds by the hypothesis for $G\in \mathcal{C}$.
This proves the case $d\le m(\log m)^2$. 

Consider the case $d\geq m(\log m)^2$.
Choose a uniformly random vertex $v$ and delete its closed neighborhood
$N[v]=N(v)\cup\{v\}$. Let $H=G-N[v]$, and let $P$ and $Q$ be the numbers of vertices and edges
deleted, respectively. Then $\E P=d+1$ and
\( Q=\sum_{u\in N(v)}d_G(u)-e(G[N(v)]).\)
We have \(2e(G[N(v)])\le(m-1)d_G(v)\), because each $u\in N(v)$ has at most $m-1$ neighbors in $N(v)$. Taking expectations in the formula for $Q$ and
applying Cauchy--Schwarz, we have
\[
    \E Q\ge\frac1n\sum_{u\in V(G)}d_G(u)^2-\frac{(m-1)d}{2}
    \ge d^2-\frac{(m-1)d}{2}.
\]
In particular, $\E(Pd-2Q)\le-d(d-m)$.
Note that the count of edges gives that $(n-P)d(H)=2e(H)=2(e(G)-Q)=nd-2Q$, implying that
$(n-P)(d(H)-d)=Pd-2Q$.

Since $H$ is an induced subgraph of $G$, $H$ belongs to $\mathcal C$ and inherits the triangle bound on each edge.
Applying the induction hypothesis to $H$ and using $\alpha(G)\ge 1+\alpha(H)$, we obtain
\[
\begin{aligned}
    (1+3c/\log m)\alpha(G)&\geq (1+3c/\log m)\cdot (1+\alpha(H))\\
    &\ge 1+3c/\log m+(n-P)\cdot f(d(H))\\
    &\ge 1+3c/\log m+(n-P)\cdot \big(f(d)+(d(H)-d)f'(d)\big)\\
    &= 1+3c/\log m+(n-P)f(d)+(Pd-2Q)f'(d),
\end{aligned}
\]
where the third inequality uses the fact that $f(x)$ is convex, and the last equality follows from $(n-P)(d(H)-d)=Pd-2Q$.
Taking expectations and using $f'(d)<0$, we derive
\[
    (1+3c/\log m)\alpha(G)\geq nf(d)+1+3c/\log m
    -\bigl((d+1)f(d)+d(d-m)f'(d)\bigr)\ge nf(d),
\]
where the last inequality follows by combining~\eqref{equ:short-1} and~\eqref{equ:short-2} under the condition $d\geq m(\log m)^2$.

This proves~\eqref{eq:short-induction}. 
Now assume that $G\in \mathcal{C}$ satisfies $d\le D$. Then $f(d)\ge f(D)$. Since $m\to \infty$ and $D/m\to\infty$,
we also have $Df(D)=(1+o(1))(\log(D/m)+c\log m)$.
Finally, using \eqref{eq:short-induction} we obtain $\alpha(G) \geq \frac{nf(d)}{1+3c/\log m}\geq (1-o(1))\frac{n}{D} \left(\log\frac Dm+c\log m\right)$, as desired. 
\end{proof}

Now we are ready to prove Theorem~\ref{thm:short} and Theorem~\ref{thm:coefficients}(ii).

\begin{proof}[Proof of Theorem~\ref{thm:short} and Theorem~\ref{thm:coefficients}(ii)]
Fix $k\ge4$ and let $t\to \infty$. Let $G$ be a $K_k$-free graph on $r(k,t)-1$ vertices with $\alpha(G)\le t-1$. The neighborhood of every vertex in $G$ is $K_{k-1}$-free and has independence number less than $t$. Thus each vertex has degree less than $D:=r(k-1,t)$. 
Similarly, by the Erd\H{o}s--Szekeres bound~\cite{ES}, the common neighborhood of the two endpoints of an edge is $K_{k-2}$-free and has fewer than $r(k-2,t)\le t^{k-3}$ vertices. Let $m:=t^{k-3}$.

Let $\mathcal C$ be the family of $K_k$-free graphs. 
By~\eqref{eq:independence}, this family satisfies the hypothesis of Lemma~\ref{lem:deletion} with $c=c_k>0$.
The Erd\H{o}s--Szekeres bound gives $D\le t^{k-2}$, while the lower bound of Brada\v{c}~\cite{Bradac} gives $D=\Omega_k\bigl(t^{k-2}/(\log t)^{2k-6}\bigr)$.
Thus both $m$ and $D/m$ tend to infinity as $t\to\infty$, verifying the remaining hypotheses of Lemma~\ref{lem:deletion}.
Note that $\log m=(k-3)\log t$ and $\log(D/m)=\log t+O_k(\log\log t)$.
Applying Lemma~\ref{lem:deletion} with $D=r(k-1,t)$ and $|V(G)|=r(k,t)-1$, we have
\[
\begin{aligned}
 t-1\ \ge\ \alpha(G)
 &\ge (1-o(1))\cdot \frac{r(k,t)-1}{r(k-1,t)}
           \cdot \bigl(\log(D/m)+c_k\log m\bigr)\\
 &= \bigl(1+(k-3)c_k+o(1)\bigr)\cdot 
           \frac{r(k,t)-1}{r(k-1,t)}\cdot \log t.
\end{aligned}
\]
Note that $1+(k-3)c_k>1$. Solving for $r(k,t)$, we derive that
\begin{equation}\label{equ:1st-recur}
 r(k,t)\le 1+\frac{(t-1)\cdot r(k-1,t)}
               {(1+(k-3)c_k+o(1))\cdot \log t}=\left(\frac{1}{1+(k-3)c_k}+o(1)\right)
               \frac{t}{\log t}\cdot r(k-1,t).
\end{equation}
This proves the direct recurrence. 
Iterating the recurrence down to $r(3,t)$ and applying Shearer's bound~\cite{Shearer} that $r(3,t)\le (1+o(1))t^2/\log t$, we obtain the second assertion of Theorem~\ref{thm:short}.

Now multiplying~\eqref{equ:1st-recur} by $(\log t)^{k-2}/t^{k-1}$ and taking
the limsup as $t\to\infty$ gives $b_k\le b_{k-1}/(1+(k-3)c_k)$.
This completes the proof
of Theorem~\ref{thm:coefficients}\textup{(ii)}.
\end{proof}

\section{Proof of Theorem~\ref{thm:main} and Theorem~\ref{thm:coefficients}\textup{(i)}}\label{sec:factorial}

Throughout, fix $k\ge 3$ and let $t\to\infty$.
In this section, we give a second proof of a constant-factor improvement
over the upper bound of Li, Rousseau and Zang~\cite{LRZ} for the Ramsey number $r(k,t)$. 

The key step is the following strengthening of OpenAI's independence
bound~\eqref{eq:independence} for $K_k$-free graphs~\cite{OpenAIInd}
at the degree scale needed to pass from $r(k-1,t)$ to $r(k,t)$.

\begin{theorem}\label{thm:ramsey-independence}
Fix $k\ge 3$. Let $G$ be a $K_k$-free graph on $n$ vertices with $\alpha(G)\le t$ and average degree at most $D$. Suppose there are fixed constants $0<a\le b$ such that
\[
 a\frac{t^{k-2}}{(\log t)^{k-3}}
 \le D\le
 b\frac{t^{k-2}}{(\log t)^{k-3}}.
\]
Then, as $t\to\infty$,
\[
 \alpha(G)\ge \frac{n\log D}{D}
 \left(1-O\left(\frac{\log\log t}{\log t}\right)\right),
\]
where the implicit constant depends only on $k$, $a$ and $b$.
\end{theorem}

The rest of this section is organized as follows.
Subsection~\ref{subsec:4.0} provides a lower bound on the number of cliques in
graphs with bounded independence number.
In Subsection~\ref{subsec:4.1}, we introduce the potentials $P_j(G,x)$
for $3\le j\le k$ and the weights assigned to vertices and cliques.
In Subsection~\ref{subsec:4.2}, we prove Lemma~\ref{lem:potential}, which
gives the uniform bound $P_j(G,x)\le (1+1/\log t)\alpha(G)$ for all
admissible $j$ and $x$.
Finally, in Subsection~\ref{subsec:4.3}, we evaluate $P_k(G,x)$
to complete the proof of Theorem~\ref{thm:ramsey-independence}. We then
apply this theorem to prove Theorem~\ref{thm:main} and part~\textup{(i)}
of Theorem~\ref{thm:coefficients}.

\subsection{Clique counts in graphs with bounded independence number}\label{subsec:4.0}

We first need a variant of a clique-counting estimate of Bohman and Mubayi~\cite{BM}.
Following Post~\cite[Lemma~1.6]{Post}, we give a short proof by extending
cliques one vertex at a time. Recall that we write $m_h(G)$ for the number of $h$-cliques in a graph $G$.

\begin{lemma}\label{lem:clique-count}
Let $h\ge 1$ and $t\ge 2$ be integers. Let $G$ be a graph with $N\ge 4t^{h-1}$ vertices and $\alpha(G)\leq t$. 
Then we have $$m_h(G)\ge \frac{N^h}{2^{h-1}h!\,t^{\binom{h}{2}}}.$$
\end{lemma}

\begin{proof}
Consider any induced subgraph $H$ of $G$. By the Caro--Wei bound, we have $t\ge \alpha(G)\ge \alpha(H) \ge |V(H)|/(1+d(H))$, where $d(H)$ denotes the average degree of $H$. This gives
\begin{equation}\label{equ:CW}
 2e(H)+|V(H)|\ge |V(H)|^2/t.
\end{equation}
Let $N_0=1$ and let $N_\ell$ be the number of ordered $\ell$-cliques in $G$. Let $a_\ell=N_{\ell+1}/N_\ell$ whenever $N_\ell>0$. 
Thus, we have $a_0=N$, and $a_\ell$ is the average number of ways to extend an ordered $\ell$-clique to an ordered $(\ell+1)$-clique.

Now choose an ordered $(\ell-1)$-clique uniformly and let $Y$ be its common neighborhood, viewed as an induced subgraph. By counting extensions by one and by two vertices, we derive 
\[
 \E|V(Y)|=\frac{N_\ell}{N_{\ell-1}}=a_{\ell-1}
 \qquad \mbox{and} \qquad
 \E[2e(Y)]=\frac{N_{\ell+1}}{N_{\ell-1}}
 =a_{\ell-1}a_\ell.
\]
Applying~\eqref{equ:CW} to $Y$, taking expectations and then using the Cauchy--Schwarz
inequality, we obtain
\[
a_{\ell-1}(a_\ell+1)
\ge \E[|V(Y)|^2]/t
\ge a_{\ell-1}^2/t.
\]
Thus $a_\ell\ge a_{\ell-1}/t-1$. Iterating this inequality and using
$a_0=N$, we find that for $1\le\ell\le h-1$,
\[
a_\ell
\ge \frac{N}{t^\ell}-\sum_{i=0}^{\ell-1}\frac{1}{t^i}
\ge \frac{N}{t^\ell}-2
\ge \frac{N}{2t^\ell}>0.
\]
Here $\sum_{i=0}^{\ell-1}\frac{1}{t^i}\le 2$ since $t\ge2$, and
$N/t^\ell\ge4$ since $N\ge4t^{h-1}$. 
Note that the product $a_0a_1\cdots a_{h-1}$ counts the ordered $h$-cliques. Dividing by $h!$, we conclude with the desired inequality
\[
m_h(G)=\frac{a_0a_1\cdots a_{h-1}}{h!}\geq \frac{N}{h!}\prod_{\ell=1}^{h-1}\frac{N}{2t^\ell}
=\frac{N^h}{2^{h-1}h!\,t^{\binom{h}{2}}}. \qedhere
\]
\end{proof}

\subsection{The potentials and their weights}\label{subsec:4.1}

Throughout, $k\ge 3$ is fixed and $t\to\infty$. Let $p=(\log t)^{-2k^2}$
and set $q_j=pt^{3-j}$ for $3\le j\le k$. For a graph $G$ and each such
$j$, we define the potential $P_j(G,x)$ as a function of the real variable $x\in [0,q_j]$. 
It assigns a weight $M_j(x)$ to each vertex of $G$ and subtracts a weight $w_{j,i}(x)$ for each $i$-clique in $G$, where $2\le i\le j$. 
Thus, writing $m_i(G)$
for the number of $i$-cliques in $G$, we set
\begin{equation}\label{def:P_j}
 P_j(G,x)=M_j(x)|V(G)|-\sum_{i=2}^j w_{j,i}(x)m_i(G).
\end{equation}
The vertex weight is given by $M_j(0)=0$ and, for $0<x\le q_j$, by
\begin{equation}\label{eq:v-weights}
  M_j(x)=2x\sqrt{1+\log\frac{p^{3(j-3)}q_3}{x}}.
\end{equation}
For large $t$, the square root is well defined since
$p^{3(j-3)}q_3/x\ge (tp^3)^{j-3}\ge 1$.
Since $M_j(x)\to0$ as $x\downarrow0$, $M_j$ is continuous at $0$.
The clique weights are given by
\begin{equation}\label{eq:weights}
 w_{j,i}(x)=
 \begin{cases}
  2x^2, & i=2,\\[2pt]
  p\,t^{\binom{i-1}{2}}x^i, & 3\le i\le j-1,\\[2pt]
  p^{-1}t^{\binom{j-2}{2}}x^{j-1}, & i=j.
 \end{cases}
\end{equation}
Note that the vertex weight satisfies
\begin{equation}\label{eq:derivative-2}
  M_j(x)-xM_j'(x)=\frac{2x^2}{M_j(x)}
  \qquad\text{for all } x\in (0,q_j).
\end{equation}

We conclude this subsection with the following lemma, which partially explains our choice of vertex and clique weights.\footnote{It is crucial that the exponent of $x$ in $w_{j,i}(x)$ is $i$ for $2\le i<j$ and $i-1$ for $i=j$.}
If $P_j(G,\cdot)$ attains
its maximum at the upper endpoint $q_j$, the lemma reduces the problem to
bounding $P_{j-1}$ on a random induced subgraph of $G$.

\begin{lemma}\label{lem:Pj-sample}
Let $G$ be a graph, and let $H$ be the induced subgraph obtained by
retaining each vertex of $G$ independently with probability $p^3$.
Then, for every $4\le j\le k$,
\[
 P_j(G,q_j)\le \E\bigl[P_{j-1}(H,q_j/p^3)\bigr].\footnote{Since $q_{j-1}=tq_j$ and $tp^3\ge1$ for large $t$, we have $q_j/p^3\le q_{j-1}$. Thus $P_{j-1}(H,q_j/p^3)$ is well defined.}
\]
\end{lemma}

\begin{proof}
We compare the contributions of vertices and cliques in the two potentials. 
Each vertex of $G$ belongs to $H$ with probability $p^3$, so its expected contribution to $P_{j-1}(H,q_j/p^3)$ equals its contribution to
$P_j(G,q_j)$ by the identity
\begin{equation}\label{equ:M_j}
    p^3 M_{j-1}(q_j/p^3)=M_j(q_j).
\end{equation}
Each $i$-clique survives with probability $p^{3i}$.
For $2\le i\le j-2$, the weight of an $i$-clique, viewed as a function of the variable $x$, is the same multiple of $x^i$ in both potentials. Hence
\[
 p^{3i}w_{j-1,i}(q_j/p^3)=w_{j,i}(q_j).
\]
For $(j-1)$-cliques, the two weights have different exponents, but
their contributions still agree in expectation at the chosen endpoint.
Indeed, substituting $q_j=pt^{3-j}$ gives
\[
 p^{3(j-1)}w_{j-1,j-1}(q_j/p^3)
 =p^2t^{\binom{j-3}{2}}q_j^{j-2}
 =p\,t^{\binom{j-2}{2}}q_j^{j-1}
 =w_{j,j-1}(q_j).
\]
Now the only remaining term is the deduction for $j$-cliques in $P_j(G,q_j)$.
Therefore
\[
 \E\bigl[P_{j-1}(H,q_j/p^3)\bigr]-P_j(G,q_j)
 =w_{j,j}(q_j)m_j(G)\ge0. \qedhere
\]
\end{proof}

\subsection{An independence bound via the potentials}\label{subsec:4.2}

In this subsection, we prove the following lemma, which bounds $\alpha(G)$ from below in terms of $P_j(G,x)$ for all admissible $j$ and $x$, even when $G$ contains a copy of $K_k$.

\begin{lemma}\label{lem:potential}
For every integer $k\ge3$, there exists $t_0=t_0(k)$ such that the
following holds for all $t\ge t_0$. Let $G$ be a graph with at most
$t^k$ vertices and $\alpha(G)\le t$. Then we have
\[
  P_j(G,x)\le (1+1/\log t)\alpha(G)
  \quad\text{for all } 3\le j\le k \text{ and } x\in [0,q_j].
\]
\end{lemma}

\begin{proof}
Let $G$ be a graph with at most $t^k$ vertices and $\alpha(G)\le t$, where $t\ge t_0(k)$ is sufficiently large. We proceed by induction on $j$, treating the base case $j=3$ and the inductive step simultaneously.
Fix $3\le j\le k$. If $j>3$, assume that the lemma holds for $j-1$ and every graph satisfying its hypotheses.
We first prove the bound at the upper endpoint $q_j$.  

\begin{claim}\label{cl:sampling-endpoint}
For every graph $G$ under consideration, $P_j(G,q_j)\le (1+1/\log t)\alpha(G)$.
\end{claim}

\begin{proof}[Proof of the claim]
The empty graph clearly satisfies the bound. Suppose first that $j=3$ and $G$ has average degree $d$. Since $M_3(q_3)=2q_3$ and $w_{3,2}(q_3)=2q_3^2$, by subtracting only the edge weights we have $P_3(G,q_3)\le |V(G)|(2q_3-dq_3^2)$. Using the inequality $ab\le (a+b)^2/4$, we have
\[
 (1+d)(2q_3-dq_3^2)=(q_3+dq_3)(2-dq_3)\leq (1+q_3/2)^2
 \le 1+1/\log t,
\]
where the last inequality holds because $q_3=(\log t)^{-2k^2}.$
Combining the above inequalities with the Caro--Wei bound, we obtain $(1+1/\log t)\cdot \alpha(G)\ge (1+1/\log t)\cdot |V(G)|/(1+d)\ge |V(G)|(2q_3-dq_3^2)\ge P_3(G,q_3)$, as claimed.

For $j\ge 4$, let $H$ be the induced subgraph obtained by
retaining each vertex of $G$ independently with probability $p^3$.
By Lemma~\ref{lem:Pj-sample} and the induction hypothesis, we have the desired conclusion
\(P_j(G,q_j)\le \E\bigl[P_{j-1}(H,q_j/p^3)\bigr]
  \le (1+1/\log t)\cdot \E[\alpha(H)]
  \le (1+1/\log t)\alpha(G)\).  
\end{proof}

Now suppose that this lemma fails at step $j$. Choose a counterexample $G$ with the fewest vertices and write $n=|V(G)|$. The empty graph is not a counterexample, so $n\ge 1$ and $\alpha(G)\ge 1$.
Choose $x$ maximizing $P_j(G,x)$ on $[0,q_j]$. 
Since $P_j(G,0)=0$ by continuity, Claim~\ref{cl:sampling-endpoint} shows that $0<x<q_j$. 
In the remainder of this proof, we keep $x$ fixed and abbreviate $P_j(F,x)$ to $P(F)$ for any induced subgraph $F$ of $G$, $M_j(x)$ to $M$, and $w_{j,i}(x)$ to $w_i$. 
For each vertex $u\in V(G)$, define its \emph{deletion cost} by 
\[
z_u=P(G)-P(G-u).
\]

Our goal is to find a vertex $v$ for which deleting $N[v]$ costs at most $1+1/\log t$, that is, $P(G)-P(G-N[v])\le 1+1/\log t$.
We approximate this cost by $\sum_{u\in N(v)}z_u$, the sum of the deletion costs of the neighbors of $v$.
In the next claim, we use the maximizing choice of $x$ to bound this sum on average. 
In the subsequent claims, we use the clique weights to
control the error in this approximation.

\begin{claim}\label{cl:mean-deletion-loss}
For every vertex $u$, $0<z_u\le M$. If $v$ is uniformly distributed over $V(G)$, then
\begin{equation}\label{eq:mean-loss}
  \E\left[\sum_{u\in N(v)} z_u\right]
  = \E[d(v)z_v] \le 1.
\end{equation}
\end{claim}

\begin{proof}[Proof of the claim]
Recall that $G$ is a counterexample with the fewest vertices.
For every vertex $u\in V(G)$, we have $P(G-u)\le (1+1/\log t)\alpha(G-u)<P(G)$, implying that $z_u>0$. 
Deleting $u$ removes its vertex weight and the weights of all cliques containing $u$, so we have
\begin{equation}\label{equ:z_x}
 0<z_u=M-\sum_{i=2}^j w_i\cdot \#\{i\text{-cliques containing }u\}
 \le M-2x^2d(u)\le M,
\end{equation}
as desired. In particular, we have $d(u)\le M/(2x^2)$. 
Summing the expression for $z_u$ over all $u\in V(G)$ counts each
$i$-clique exactly $i$ times. Dividing this sum by $n$, we obtain
\begin{equation}\label{equ:E[z_v]}
  \E[z_v]=M-\frac{1}{n}\sum_{i=2}^j iw_im_i(G),
\end{equation}
where $v$ is uniformly distributed over $V(G)$.
The derivative of $P_j(G,x)$ vanishes at any interior maximum, i.e., $\frac{\partial}{\partial x} P_j(G,x)=0$. Multiplying this derivative by $x$ and using the fact that the $j$-clique weight has exponent $j-1$ in $x$, we have
\[
 nxM_j'(x)=\sum_{i=2}^j i w_i m_i(G)-w_jm_j(G).
\]
Combining the two preceding equations with \eqref{eq:derivative-2}, we obtain
\[
 \E[z_v]=M-xM_j'(x)-\frac{w_jm_j(G)}n=\frac{2x^2}{M}-\frac{w_jm_j(G)}n\le\frac{2x^2}{M}.
\]
By double counting, we have $\E\left[\sum_{u\in N(v)} z_u\right] = \E[d(v)z_v]$. 
Since $d(u)\le M/(2x^2)$ and $z_u>0$ for every vertex $u$, it holds that $\E[d(v)z_v]\le (M/(2x^2))\E[z_v]\le 1$, completing the proof of~\eqref{eq:mean-loss}.
\end{proof}

Let $r$ be the maximum number of common neighbors of the endpoints of an edge in $G$. 
The next claim bounds $r$, which will allow us to control the overcounting of cliques in $\sum_{u\in N[v]}z_u$.

\begin{claim}\label{cl:common-neighbor-bound}
We have $r<1/\big(x(\log t)^2\big)$ and $M=O_k(x\sqrt{\log t})$.
In particular,
\begin{equation}\label{eq:codegree}
  (r+2)M=O_k\bigl((\log t)^{-3/2}\bigr).
\end{equation}
\end{claim}

\begin{proof}[Proof of the claim]
Since $G$ is a counterexample with $\alpha(G)\ge 1$, it follows that
\[
 nM\ge P(G)>(1+1/\log t)\alpha(G)>1.
\]
Since $p^{3(j-3)}q_3\le1$, we have $M\le 2x\sqrt{1+\log(1/x)}$.
Using $n\le t^k$ and $1+\log(1/x)\le 1/x$,
\[
  1<nM\le 2t^kx\sqrt{1+\log(1/x)}\le 2t^k\sqrt{x}.
\]
It follows that $\log(1/x)\le 2k\log t+\log 4$ and hence
$M=O(x\sqrt{\log (1/x)})=O_k(x\sqrt{\log t})$.

Now suppose an edge $uy$ has $r\ge 1/\big(x(\log t)^2\big)$ common neighbors; let $R$ denote the set of these common neighbors. 
Since $x\le q_j=pt^{3-j}$, we have $r\ge t^{j-3}/(p(\log t)^2)\ge 4t^{j-3}$. 
By Lemma~\ref{lem:clique-count} with $h=j-2$ for $j\ge 4$, and by $m_1(G[R])=r$ for $j=3$, there are at least 
\[
\frac{r^{j-2}}{2^{j-3}(j-2)!\,t^{\binom{j-2}{2}}}
\]
$(j-2)$-cliques in $G[R]$.
Any such $(j-2)$-clique together with $u, y$ gives a distinct $j$-clique in $G$ containing the vertex $u$. By~\eqref{eq:weights}, their total weight is at least
\[
 \frac{r^{j-2}}{2^{j-3}(j-2)!\, t^{\binom{j-2}{2}}}\cdot p^{-1} t^{\binom{j-2}{2}}x^{j-1}=\frac{x^{j-1}r^{j-2}}{2^{j-3}(j-2)!\,p}
 \ge \frac{x}{2^{j-3}(j-2)!\,p(\log t)^{2(j-2)}}
 >M,
\]
where the last inequality follows from $p=(\log t)^{-2k^2}$ and $M=O_k(x\sqrt{\log t})$. 
By the expression of $z_u$ in~\eqref{equ:z_x}, we obtain that $z_u<0$, contradicting $z_u>0$. 
This proves the upper bound on $r$.  
Using $M=O_k(x\sqrt{\log t})$ and $x\le p\le (\log t)^{-4}$, we can show $(r+2)M=O_k\bigl((\log t)^{-3/2}\bigr)$.
\end{proof}

It remains to compare the cost of deleting the entire closed neighborhood $N[v]$ with the sum of the individual deletion costs of the neighbors of $v$.
The proof of the next claim shows that
\(
\E[P(G)-P(G-N[v])]=\E\left[\sum_{u\in N[v]}z_u\right]+o(1).
\)

\begin{claim}\label{cl:closed-neighborhood-deletion}
If $v$ is uniformly distributed over $V(G)$, then $\E[P(G)-P(G-N[v])]\le 1+1/\log t$.
\end{claim}

\begin{proof}[Proof of the claim]
For every $v\in V(G)$, let $\delta_v=P(G)-P(G-N[v])$. 
Let $\mathcal C$ be the family of all cliques in $G$ of orders $2$ through $j$.
Fix such an $i$-clique $C$ and write $a_v=|C\cap N[v]|$. 
For any fixed edge $uy$ in $C$, we have
\(u,y\in N[v]\) if and only if \(v\in\{u,y\}\cup(N(u)\cap N(y))\); 
by the definition of $r$, there are at most $r+2$ such choices of $v$. Let $\#_C$ denote the number of pairs $(uy,v)$ with $uy\in E(C)$ and $u,y\in N[v]$. 
Counting these pairs in two ways, we obtain
\begin{equation}\label{equ:err}
  \sum_{v:\,a_v\ge1}(a_v-1)\le \sum_{v\in V(G)}\binom{a_v}{2}=\#_C\le (r+2)\binom{i}{2}.
\end{equation}
Now observe that if $a_v\ge 1$, the weight of $C$ is subtracted $a_v$ times in $\sum_{u\in N[v]}z_u$ but only once in $\delta_v$. 
If we write $a_+=\max\{a,0\}$, then we have
\[
 \delta_v-\sum_{u\in N[v]}z_u
 =\sum_{C\in\mathcal C}w_{|C|}\cdot \bigl(|C\cap N[v]|-1\bigr)_+.
\]
Averaging over all $v\in V(G)$ and using \eqref{equ:err}, we obtain 
\begin{align*}
 \E[\delta_v] - \left(\E[z_v]+\E[d(v)z_v]\right)
 &=\frac{1}{n}\sum_{v\in V(G)}\sum_{C\in\mathcal C}w_{|C|}\cdot \bigl(|C\cap N[v]|-1\bigr)_+\\
 &=\frac{1}{n}\sum_{C\in\mathcal C} w_{|C|}\cdot \sum_{v\in V(G)}\bigl(|C\cap N[v]|-1\bigr)_+\\
 &=\frac{1}{n}\sum_{C\in\mathcal C} w_{|C|}\cdot \sum_{v:~|C\cap N[v]|\ge 1}\bigl(|C\cap N[v]|-1\bigr)\le \frac{r+2}{n}\sum_{i=2}^j\binom i2w_im_i(G).
\end{align*}
By \eqref{equ:E[z_v]}, we have $\sum_{i=2}^j i w_i m_i(G)=n(M-\E z_v)<nM$. 
Since $\binom i2\le (j-1)i/2$, the right-hand side of the above inequality is at most $\frac{j-1}{2}(r+2)M$.
Now using Claims~\ref{cl:mean-deletion-loss} and~\ref{cl:common-neighbor-bound}, we obtain that
\[
 \E[\delta_v]
 \le 1+M+\frac{j-1}{2}(r+2)M
 =1+O_k\bigl((\log t)^{-3/2}\bigr)
 \le 1+1/\log t.
\]
This completes the proof of this claim. 
\end{proof}

By Claim~\ref{cl:closed-neighborhood-deletion}, there exists some vertex $v\in V(G)$ satisfying $P(G)-P(G-N[v])\le 1+1/\log t$.
The induced subgraph $G-N[v]$ clearly has at most $t^k$ vertices and $\alpha(G-N[v])\le t$. Since $G$ is a minimum counterexample, $G-N[v]$ satisfies the lemma for $j$. 
So $P(G-N[v])\le (1+1/\log t)\alpha(G-N[v])$. Therefore, we can derive that
\[
 \begin{aligned}
 P(G)\le (1+1/\log t) + P(G-N[v])\le (1+1/\log t)\cdot \bigl(1+\alpha(G-N[v])\bigr)\le (1+1/\log t)\alpha(G).
 \end{aligned}
\]
This contradicts the choice of $G$ and completes the proof of Lemma~\ref{lem:potential}.
\end{proof}

\subsection{Completing the proof}\label{subsec:4.3}

We first prove Theorem~\ref{thm:ramsey-independence} using the bound $(1+1/\log t)\alpha(G)\ge P_k(G,x)$ from Lemma~\ref{lem:potential}.

\begin{proof}[Proof of Theorem~\ref{thm:ramsey-independence}]
Let $k\ge 3$ and $t\to \infty$.
Let $G$ be a $K_k$-free graph on $n$ vertices with $\alpha(G)\le t$ and average degree at most $D$, where
\(a\le D(\log t)^{k-3}/t^{k-2}\le b\) for constants $b\ge a>0$.

By Lemma~\ref{lem:clique-count}, any $K_k$-free graph with independence number at most $t$ has fewer than $4t^{k-1}$ vertices. In particular, $n<4t^{k-1}\le t^k$ for $t\ge 4$, so we may apply Lemma~\ref{lem:potential} at $j=k$, namely
\begin{equation}\label{equ:goal-4.1}
(1+1/\log t)\alpha(G)\ge P_k(G,x)=n\cdot M_k(x)-\sum_{i=2}^k w_{k,i}(x)m_i(G) \mbox{ for all } x\in [0,q_k].
\end{equation}

We first choose $x$ in terms of $D$ to obtain a good lower bound on
the combined contribution of the vertex and edge terms to $P_k(G,x)$.
Writing $d$ for the average degree of $G$, we have
\[
  f(x):=nM_k(x)-2x^2e(G)
  =n(M_k(x)-dx^2)\ge n(M_k(x)-Dx^2).
\]
For fixed $D$, we seek a value of $x\in [0,q_k]$ that nearly maximizes the right-hand side. 
The expression vanishes at \(x=0\). 
For \(0<x\le q_k\), let \(s=Dx\).
Then this amounts to maximizing
\[
  D(M_k(x)-Dx^2)=DM_k(s/D)-s^2=2s\sqrt{\log D+1+\log\!\bigl(p^{3(k-3)}q_3\bigr)-\log s}-s^2.
\]
Since $p^{3(k-3)}q_3\le1$, the above expression is negative for $s>2\sqrt{1+\log D}$ and is $O(\sqrt{\log D})$ for $0< s<1$, as $s^2\log(1/s)=O(1)$. Thus we may focus on the range
$1\le s\le 2\sqrt{1+\log D}$. Throughout this range,
$\log s=O(\log\log D)$. Moreover, since $p$ and $q_3$ are powers of $\log t$, $\log(p^{3(k-3)}q_3)=O_k(\log\log t)$.
As $\log D\sim(k-2)\log t$, it follows that uniformly in this range,
\[
  D(M_k(x)-Dx^2)=2s\sqrt{\log D}-s^2+O(\log\log t)
  =\log D-\bigl(s-\sqrt{\log D}\bigr)^2+O(\log\log t).
\]
We thus take $s=\sqrt{\log D}$, or equivalently,
\begin{equation}\label{equ:u-value}
 x=\sqrt{\log D}/D.  
\end{equation}
This choice is admissible since $x/q_k=O((\log t)^k/(tp))=o(1)$.
With this choice, we have
\[
  f(x)\ge\frac{n}{D}\left(\log D-O(\log\log t)\right).
\]

It remains to bound the terms for $3\le i<k$, since $m_k(G)=0$. Note that in this case, we have $k\ge 4$. The common neighborhood of an $\ell$-clique is $K_{k-\ell}$-free with independence number at most $t$, so by Lemma~\ref{lem:clique-count} its order is at most $4t^{k-\ell-1}$. Starting from a vertex of $G$ and extending one vertex at a time, we obtain
\[
 \frac{m_i(G)}n\le \frac{4^{i-1}t^{k-2}t^{k-3}\cdots t^{k-i}}{i!}
 =O_k\left(t^{(i-1)(k-2)-\binom{i-1}{2}}\right).
\]
By~\eqref{eq:weights} and~\eqref{equ:u-value}, we have $w_{k,i}(x)=pt^{\binom{i-1}{2}}x^i=pt^{\binom{i-1}{2}}(\sqrt{\log D}/D)^{i}$.
Thus, we have
\[
 D\cdot w_{k,i}(x)\frac{m_i(G)}n=O\left(p(\log D)^{i/2}
       \left(\frac{t^{k-2}}D\right)^{i-1}\right)=O\left((\log t)^{-2k^2+i/2+(k-3)(i-1)}\right)=o(1),
\]
where the final estimate follows from 
\(-2k^2+i/2+(k-3)(i-1) <-k^2\) for $k\ge 4$.

Combining these estimates with \eqref{equ:goal-4.1} gives
\[
 (1+1/\log t)\alpha(G)
 \ge P_k(G,x)
 \ge\frac nD\bigl(\log D-O(\log\log t)\bigr)=\frac{n\log D}{D}\left(1-O\left(\frac{\log \log t}{\log t}\right)\right),
\]
where the last equation holds because $\log D=(k-2+o(1))\log t$. 
Now dividing by $1+1/\log t$ and collecting the relative error, we complete the proof of Theorem~\ref{thm:ramsey-independence}.
\end{proof}

We conclude the paper by deriving Theorem~\ref{thm:main} and
Theorem~\ref{thm:coefficients}\textup{(i)} from
Theorem~\ref{thm:ramsey-independence}.

\begin{proof}[Proof of Theorem~\ref{thm:main} and
Theorem~\ref{thm:coefficients}\textup{(i)}]
Fix $k\ge3$ and let $G$ be a $K_k$-free graph on $n=r(k,t)-1$
vertices with $\alpha(G)<t$. Since the neighborhood of every vertex is $K_{k-1}$-free with independence number less than $t$, the maximum degree of $G$ satisfies
$\Delta(G)<r(k-1,t)$.

Let $D$ be an upper bound on $r(k-1,t)$ of order
$t^{k-2}/(\log t)^{k-3}$. By Theorem~\ref{thm:ramsey-independence},
\[
  t>\alpha(G)\ge \frac{n\log D}{D}
  \left(1-O\left(\frac{\log\log t}{\log t}\right)\right).
\]
Since $\log D=(k-2)\log t+O_k(\log\log t)$, it follows that
\begin{equation}\label{eq:ramsey-step}
  r(k,t)=n+1\le \frac{t\cdot D}{(k-2)\log t}
  \left(1+O\left(\frac{\log\log t}{\log t}\right)\right).
\end{equation}

We first prove the quantitative form of Theorem~\ref{thm:main},
namely,
\begin{equation}\label{equ:ind-main}
r(k,t)\le \frac{t^{k-1}}{(k-2)!(\log t)^{k-2}}
\left(1+O_k\left(\frac{\log\log t}{\log t}\right)\right),   
\end{equation}
by induction on $k$. For $k=3$, this follows from~\eqref{eq:ramsey-step}
by taking $D=r(2,t)=t$. For $k\ge4$, the induction hypothesis allows us to take
\[
  D=\frac{t^{k-2}}{(k-3)!(\log t)^{k-3}}
  \left(1+C_k\frac{\log\log t}{\log t}\right)
\]
for a suitable constant $C_k$. Substituting this into~\eqref{eq:ramsey-step} proves \eqref{equ:ind-main},
completing the induction.

To prove Theorem~\ref{thm:coefficients}\textup{(i)}, fix $k\ge4$ and
let $A>b_{k-1}$ be arbitrary. By the definition of $b_{k-1}$, we may take
$D=At^{k-2}/(\log t)^{k-3}$ for all sufficiently large $t$.
Applying~\eqref{eq:ramsey-step} gives
\[
  r(k,t)\le \left(\frac{A}{k-2}+o(1)\right)
  \frac{t^{k-1}}{(\log t)^{k-2}}.
\]
Thus $b_k\le A/(k-2)$. Now let $A\downarrow b_{k-1}$, implying that $b_k\le b_{k-1}/(k-2)$. An easy iteration then yields $b_k\le b_3/(k-2)!$, proving Theorem~\ref{thm:coefficients}\textup{(i)}.
\end{proof}

For $k=3$, our argument yields a short new proof of Shearer's
asymptotic upper bound $r(3,t)\le (1+o(1))t^2/\log t$.
We present this proof separately in Appendix~\ref{app:shearer}.

\section*{Declaration of AI use}
The authors used ChatGPT (GPT-6.2 Astra) to help develop the deletion
argument for Theorem~\ref{thm:coefficients}\textup{(ii)} and the potential
function argument for Theorems~\ref{thm:main} and~\ref{thm:coefficients}\textup{(i)}.
ChatGPT also assisted with proofreading the manuscript.
The authors directed the research, extensively rewrote the proofs
and independently verified all arguments. They take full responsibility
for the content and correctness of the manuscript.

\clearpage
\appendix
\section{A new proof of Shearer's theorem}\label{app:shearer}

In this appendix, we give a new, self-contained proof of Shearer's theorem using
our potential function approach. The argument is particularly
simple for $k=3$, since only vertices and edges contribute to
the potential in a triangle-free graph.

\begin{theorem}[Shearer~{\cite{Shearer}}]
Let $G$ be a triangle-free graph on $n$ vertices with average degree at most $D$.
Then its independence number satisfies
\[
  \alpha(G)\ge (1-o(1))\frac{n\log D}{D}
  \qquad\text{as }D\to\infty.
\]
In particular, $r(3,t)\le (1+o(1))t^2/\log t$ as $t\to\infty$.
\end{theorem}

\begin{proof}
Fix $0<p\le 1$. For $0<x\le p$, let
\[
  M(x)=2x\sqrt{1+\log(p/x)}
  \qquad\text{and}\qquad
  P(G,x)=nM(x)-2x^2e(G),
\]
and set $M(0)=P(G,0)=0$ by continuity.
We prove by induction on $n$ that every $n$-vertex triangle-free graph $G$ satisfies
\begin{equation}\label{equ:appex-claim}
  \max_{0\le x\le p} P(G,x)\le (1+2p)\alpha(G).
\end{equation}
The case $n=0$ is clear. Suppose that $n\ge 1$ and let $d^*$ be the average
degree of $G$. Choose $x$ maximizing $P(G,x)$ on $[0,p]$.

We first consider the case $x=p$. Using the fact $(1+d^*)(2p-d^*p^2)\le (1+p/2)^2\le 1+2p$ and the Caro--Wei bound, we have the desired inequality
\[
  P(G,p)=n(2p-d^*p^2)
  \le \frac{n(1+2p)}{1+d^*}
  \le (1+2p)\alpha(G).
\]

As $P(G,0)=0$, we may now assume that $x\in(0,p)$.
By the maximality of \(x\), we have \(\partial_xP(G,x)=0\), which implies that \(M'(x)=2d^*x\).
Direct differentiation gives $M'(u)=\frac{1+2\log(p/u)}{\sqrt{1+\log(p/u)}}$ for every \(u\in(0,p)\), and hence
\begin{equation}\label{equ:appex}
0<uM'(u)=M(u)-2u^2/M(u)<M(u)
\end{equation}
In particular, this shows that $M$ is increasing on $[0,p]$ and hence $M(x)\le M(p)=2p$.

Choose a uniformly random vertex $v$ and let $G_v=G-N[v]$.
Since $N(v)$ is independent, each deleted edge has exactly one endpoint in $N(v)$.
Thus
\[
  \E[e(G)-e(G_v)]
  =\E\Bigl[\sum_{u\in N(v)}d(u)\Bigr]
  =\frac{1}{n}\sum_{u\in V(G)}d(u)^2\ge (d^*)^2.
\]
Using $\E[|N[v]|]=1+d^*$, $M'(x)=2d^*x$ and \eqref{equ:appex}, we obtain
\begin{align*}
  \E[P(G,x)-P(G_v,x)]
  &\le (1+d^*)M(x)-2(d^*x)^2\\
  &=M(x)+d^*\bigl(M(x)-xM'(x)\bigr)
  =M(x)+\frac{xM'(x)}{M(x)}\le 2p+1.
\end{align*}
Thus there exists some $v\in V(G)$ such that $P(G,x)\le P(G_v,x)+1+2p$. Using induction and the fact that we can add $v$ to any independent set in $G_v$, 
the right-hand side
is at most $(1+2p)(1+\alpha(G_v))\le(1+2p)\alpha(G)$.
This completes the proof of \eqref{equ:appex-claim}.

Now take $p=1/\log D$ and $x=\sqrt{\log D}/D$ in \eqref{equ:appex-claim}. For large $D$ we have
$x\le p$ and $1+\log(p/x)=(1+o(1))\log D$. Since $d^*\le D$, it follows that
\[
  \alpha(G)\ge \frac{P(G,x)}{1+2p}
  \ge \frac{n(M(x)-Dx^2)}{1+2p}
  =(1-o(1))\frac{n\log D}{D}.
\]
Finally, let $G$ be a triangle-free graph on $n=r(3,t)-1$ vertices with
$\alpha(G)<t$. Since every neighborhood is independent, $\Delta(G)<t$.
Taking $D=t$ gives $n\le (1+o(1))t^2/\log t$.
\end{proof}

\end{document}